\documentclass[english]{amsart}
\usepackage{mathscinet}
\usepackage{babel}
\usepackage{amsmath}
\usepackage{amsthm}
\usepackage{amssymb}
\usepackage[utf8]{inputenc}
\usepackage{graphicx}
\usepackage{float}
\usepackage[colorlinks = true, urlcolor = blue, linkcolor = blue, citecolor = blue, breaklinks = true]{hyperref}
\usepackage{breakcites}
\usepackage[dvipsnames]{xcolor}
\usepackage{tikz-cd}
\usetikzlibrary{spath3, intersections}
\usetikzlibrary{
  knots,
  hobby,
  decorations.pathreplacing,
  shapes.geometric,
  calc
}

\tikzset{
  knot diagram/every strand/.append style={
    ultra thick,
    red
  },
  show curve controls/.style={
    postaction=decorate,
    decoration={show path construction,
      curveto code={
        \draw [blue, dashed]
        (\tikzinputsegmentfirst) -- (\tikzinputsegmentsupporta)
        node [at end, draw, solid, red, inner sep=2pt]{};
        \draw [blue, dashed]
        (\tikzinputsegmentsupportb) -- (\tikzinputsegmentlast)
        node [at start, draw, solid, red, inner sep=2pt]{}
        node [at end, fill, blue, ellipse, inner sep=2pt]{}
        ;
      }
    }
  },
  show curve endpoints/.style={
    postaction=decorate,
    decoration={show path construction,
      curveto code={
        \node [fill, blue, ellipse, inner sep=2pt] at (\tikzinputsegmentlast) {}
        ;
      }
    }
  }
}
\usepackage{url}
\usepackage{dcolumn}
\usepackage{xcolor}
\usepackage{tikz}
\usetikzlibrary{decorations.markings}
\usepackage{mathtools}
\usepackage{nicematrix}
\usepackage{mathrsfs}
\usepackage{booktabs}
\usepackage{pdfpages}
\usepackage{bbm}
\usepackage{enumitem}
\usepackage{scalerel}
\usetikzlibrary{matrix,arrows,chains}
\newtheorem*{theorem*}{Theorem}
\newtheorem{prop}{Proposition}[section]
\newtheorem{thm}[prop]{Theorem}
\newtheorem*{thm*}{Theorem}
\newtheorem{cor}[prop]{Corollary}
\newtheorem{lem}[prop]{Lemma}

\theoremstyle{definition}

\newtheorem*{quest*}{Question}
\newtheorem*{cor*}{Corollary}
\newtheorem*{conj*}{Conjecture}

\usepackage[left=3cm,right=3cm]{geometry}
\usepackage{stackengine,wasysym}

\makeatletter
\tikzcdset{
  open/.code     = {\tikzcdset{hook, circled};},
  closed/.code   = {\tikzcdset{hook, slashed};},
  open'/.code    = {\tikzcdset{hook', circled};},
  closed'/.code  = {\tikzcdset{hook', slashed};},
  circled/.code  = {\tikzcdset{markwith = {\draw (0,0) circle (.375ex);}};},
  slashed/.code  = {\tikzcdset{markwith = {\draw[-] (-.0ex,-.4ex) -- (.0ex,.4ex);}};},
  markwith/.code ={
    \pgfutil@ifundefined%
    {tikz@library@decorations.markings@loaded}%
    {\pgfutil@packageerror{tikz-cd}{You need to say %
      \string\usetikzlibrary{decorations.markings} to use arrows with markings}{}}{}%
    \pgfkeysalso{/tikz/postaction = {
      /tikz/decorate,
      /tikz/decoration={markings, mark = at position 0.5 with {#1}}}
    }
  },
}
\makeatother

\DeclareMathOperator{\A}{\mathbb{A}}

\DeclareMathOperator{\id}{id}

\DeclareMathOperator{\Hom}{Hom}

\DeclareMathOperator{\im}{im}

\renewcommand{\ker}{\kerr}
\DeclareMathOperator{\kerr}{ker}
\DeclareMathOperator{\coker}{coker}
\renewcommand{\lim}{\limi}
\DeclareMathOperator{\limi}{lim}

\DeclareMathOperator{\Sm}{Sm}

\DeclareMathOperator{\Nis}{Nis}

\DeclareMathOperator{\KK}{\underline{K}}

\DeclareMathOperator{\MW}{MW}

\DeclareMathOperator{\fib}{fib}

\DeclareMathOperator{\mot}{mot}

\graphicspath{ {./Bilder/} }
\tikzset{double line with arrow/.style args={#1,#2}{decorate,decoration={markings,%
mark=at position 0 with {\coordinate (ta-base-1) at (0,1pt);
\coordinate (ta-base-2) at (0,-1pt);},
mark=at position 1 with {\draw[#1] (ta-base-1) -- (0,1pt);
\draw[#2] (ta-base-2) -- (0,-1pt);
}}}}

\tikzset{%
    symbol/.style={%
        draw=none,
        every to/.append style={%
            edge node={node [sloped, allow upside down, auto=false]{$#1$}}}
    }
}

\tikzset{
  open/.style = {decoration = {markings, mark = at position 0.5 with { \node[transform shape, scale = .8] {$\circ$}; } }, postaction = {decorate} }
}

\begin{document}

\title{The motivic Hurewicz map is finally epic}

\author[Wittich]{Thor Wittich}
\address[Wittich]{
Department of Mathematics, Universit\"{a}t Osnabr\"{u}ck, 
Albrechtstrasse 28a, 49076 Osnabr\"{u}ck,
Germany}
\email{thor.wittich@uni-osnabrueck.de}

\begin{abstract}
Over a perfect field $k$, we show that the image and kernel of any morphism $\varphi \colon G \to H$ between strongly $\A^1$-invariant sheaves of groups are again strongly $\A^1$-invariant. If $H$ is abelian, we additionally obtain the strict $\A^1$-invariance of the cokernel. As a consequence, the motivic Hurewicz map is an epimorphism in degree one.
\end{abstract}
\maketitle

%{ \hypersetup{hidelinks} \tableofcontents }

\section{Introduction}
In his seminal book \cite{MR2934577}, Morel used the $\A^1$-derived category $D_{\A^1}(k)$ to define a motivic analogue of ordinary homology, called $\A^1$-homology. Afterwards he established many properties analogous to the ones from classical algebraic topology. In particular, for $n \geq 2$ and any pointed $\A^1$-$(n-1)$-connected Nisnevich sheaf $X$, he showed that the reduced homology sheaves $\underline{\tilde{H}}_i{}^{\hspace{-3.5pt}\A^1}(X)$ vanish for $0 \leq i \leq n-1$ and that the Hurewicz map $h \colon \underline{\pi}_n^{\A^1}(X) \to \underline{H}_n^{\A^1}(X)$ is an isomorphism \cite[Theorem~6.37]{MR2934577}. For a pointed $\A^1$-connected $X$, Morel showed that the Hurewicz map $h \colon \underline{\pi}_1^{\A^1}(X) \to \underline{H}_1^{\A^1}(X)$ is initial among morphisms from $\underline{\pi}_1^{\A^1}(X)$ to strictly $\A^1$-invariant abelian sheaves, and expected $h$ to be an epimorphism with kernel given by the commutator subsheaf
\cite[Theorem~6.35 and Remark~6.36]{MR2934577}.

\hfill

Roughly a decade later, Choudhury and Hogadi gave a proof that the Hurewicz map in degree one is indeed an epimorphism over any perfect field \cite[Theorem 1.2]{MR4442407}. This statement follows from their more general assertion that every $\A^1$-invariant quotient of a strongly $\A^1$-invariant sheaf of groups is again strongly $\A^1$-invariant. Unfortunately, as also Balwe, Hogadi and Sawant acknowledge at the beginning of Section 4 of \cite{BHS25}, there is a known gap in the proof of \cite[Lemma 2.9]{MR4442407}, on which Choudhury and Hogadi's argument relies. 

In their work on the Whitehead theorem for nilpotent motivic spaces, Asok, Bachmann and Hopkins circumvented this gap by taking the assertion about quotients as an additional hypothesis. That is, they proved that $h$ is an epimorphism if every $\A^1$-invariant quotient of $\underline{\pi}_1^{\A^1}(X)$ is strongly $\A^1$-invariant \cite[Definition 2.6, Lemma 4.1 and Remark 4.2]{MR4998433}.

\hfill

In this short note we give a complete proof of \cite[Theorem 1.5]{MR4442407}, circumventing the gap in the proof of Lemma 2.9 of loc.\ cit., and deduce that $h$ is an epimorphism over every perfect field $k$.
\begin{theorem*}[Theorem \ref{im and coker}, Proposition \ref{prop} and Corollary \ref{Hur}]
Let $k$ be a perfect base field and let $\varphi \colon G \to H$ be a morphism between strongly $\A^1$-invariant sheaves of groups. Then:
\begin{enumerate}
\item[(i)] The sheaves $\im(\varphi)$ and $\ker(\varphi)$ are strongly $\A^1$-invariant.
\item[(ii)] The sheaf of cosets $H/\im(\varphi)$ is $\A^1$-invariant.
\item[(iii)]  If $H$ is abelian, then $\im(\varphi)$ and $\coker(\varphi)$ are strictly $\A^1$-invariant.
\end{enumerate}
As a consequence, the Hurewicz map
$h \colon \underline{\pi}_1^{\A^1}(X) \to \underline{H}_1^{\A^1}(X)$ is an epimorphism for every pointed $\A^1$-connected Nisnevich sheaf $X$.
\end{theorem*}
As an application, the main result of Wendt and Wittich \cite{ww} now holds for every perfect base field $k$ of characteristic not $2$, instead of only for algebraically closed ones. That is, over such fields, the complement $\A^3 \setminus i(\A^1)$ of any closed embedding $i \colon \A^1 \hookrightarrow \A^3$ admits a universal $\KK_2^{\MW}$-covering, whose first $\A^1$-homology sheaf is a rectification invariant \cite[Construction 4.3, Theorem 4.8 and Proposition 4.13]{ww}.

\hfill

Whether the kernel $\ker(h)$ is always the commutator subsheaf remains open, but the calculation for knot complements in Theorem 4.8 and Remark 4.9 of \cite{ww} suggests that one may have to pass to its strong $\A^1$-localization.

\hfill

\textbf{Acknowledgements.} The author wishes to thank Markus Spitzweck for their comments on an early draft of this note.

\hfill

\textbf{AI declaration.} The argument for the $\A^1$-invariance of the sheaf of cosets in Lemma 2.1 together with Proposition 2.2 is entirely due to the author. Based on this, the author established the strict $\mathbb A^1$-invariance of the cokernel in the case of an abelian codomain $H$ and consequently proved Corollary 2.4 without the use of AI. When consulted for proofreading on an earlier draft, ChatGPT-6.3 Astra suggested extending the argument to non-abelian groups $H$ to obtain a proof of \cite[Theorem 1.5]{MR4442407}, and fixed a few typos and the like.

\section{The argument}
In everything that follows we work over a perfect base field $k$ and all sheaves are sheaves on the site $\Sm_k = \Sm_k^{\Nis}$. If we don't specify their codomain, these are sheaves of spaces.

\hfill

For a morphism $\varphi \colon G \to H$ between sheaves of groups we consider the fiber $F$ of the induced map $B\varphi \colon BG \to B\hspace{-1pt}H$, where $B = B_{\Nis}$ is the Nisnevich classifying space. It is well known that this fiber has a natural action of $H \simeq \Omega B\hspace{-1pt}H$, whose definition we recall. 

If $U \in \Sm_k$, the map $B\varphi(U)$ sends a $G$-torsor $p \colon U \to BG$ to the $H$-torsor $B\varphi \circ p \colon U \to B\hspace{-1pt}H$, also denoted by $\varphi_*p$. Therefore, an element of $F(U)$ is a pair $(p, \tau)$ consisting of a $G$-torsor $p \colon U \to BG$ together with a trivialization $\tau \colon \varphi_*p \simeq H_U$. For an element $a \in H(U)$, the $H$-action on $F$ is the translation action in the second coordinate, i.e., it is $a \cdot (p,\tau) = (p, t_a \circ \tau)$ where $t_a$ denotes the translation by $a$.

\begin{lem}
Let $\varphi \colon G \to H$ be a morphism of sheaves of groups on $\Sm_k$ and let $F = \fib(B\varphi)$ be the fiber of the induced map on classifying spaces. Then the sheaf of cosets $H/\im(\varphi)$ is isomorphic to $\underline{\pi}_0^{\Nis}(F)$.
\end{lem}
We believe this statement is known. For instance, the special case where $\varphi$ is an inclusion can be found at the beginning of Section 2.4 of \cite{MR3748687}. Moreover, Beardsley and Fox show in \cite[Example 3.42]{arXiv:2407.21210} that the fiber $F$ is given by the quotient stack $[H/G]$ for any morphism $\varphi \colon G \to H$ between group objects in an arbitrary $\infty$-topos. If the given $\infty$-topos is a sheaf topos and the group objects are sheaves of groups, it should be known that this quotient stack agrees on $\pi_0$ with the quotient sheaf $H/\im(\varphi)$. For completeness, we present a proof of the above lemma in our setting.
\begin{proof}
First we compute $\underline{\pi}_0^{\Nis}(F)$ at stalks. For this we let $R$ denote an essentially smooth henselian local ring and consider an element $(p,\tau) \in F(R)$. Since every Nisnevich $G$-torsor is trivial over $R$, we may choose a trivialization $u \colon G_R \simeq p$ and obtain an $H_R$-equivariant automorphism 
$$H_R \simeq \varphi_*G_R \xrightarrow{\varphi_*u} \varphi_*p \xrightarrow{\tau} H_R$$
of the trivial torsor. It is well-known that any such automorphism is given by translation by a unique $a \in H(R)$; see, for instance, Section 1.2.1 of \cite{MR4406561}. This allows us to write $\tau \circ \varphi_*u = t_a$, so that $u$ defines an isomorphism $(G_R,t_a) \simeq (p,\tau)$. Hence every component of $F(R)$ has a representative of the form $(G_R,t_a)$.

As $F(R)$ is a groupoid, two such representatives $(G_R,t_a)$ and $(G_R,t_b)$ lie in the same component if and only if they are isomorphic, which is equivalent to the existence of an automorphism $u$ of $G_R$ such that $t_b \circ \varphi_*u = t_a$. Since $G_R$ is a trivial torsor, every such $u$ is given by multiplication with some $g \in G(R)$, so that $\varphi_*u$ is translation by $\varphi(g)$. This gives us $b\varphi(g) = a$, from which we obtain $b^{-1}a \in \im(\varphi)$. Therefore, mapping $a$ to the component containing $(G_R,t_a)$ defines a bijection $H(R)/\varphi(G(R)) \to \pi_0(F(R))$. The same assignment defines a map of presheaves $$H(-)/\varphi(G(-)) \to \pi_0(F(-)),$$
which yields a map 
$$H/\im(\varphi) \to \underline{\pi}_0^{\Nis}(F)$$
after sheafification. By the above calculation on the level of stalks, it is an isomorphism.
\end{proof}
\begin{prop}\label{prop}
Let $\varphi \colon G \to H$ be a morphism between strongly $\A^1$-invariant sheaves of groups. Then the sheaf of cosets $H/\im(\varphi)$ is $\A^1$-invariant.
\end{prop}
\begin{proof}
Since $G$ and $H$ are strongly $\A^1$-invariant, Corollary 2.25 and Proposition 2.28 from the second chapter of \cite{MR1813224} show that also the fiber $F$ is $\A^1$-local (see also Lemma 3.1.3 of \cite{MR4430935}). By the previous Lemma we thus have $$\underline{\pi}_0^{\A^1}(F) = \underline{\pi}_0^{\Nis}(L_{\mot}F) \cong \underline{\pi}_0^{\Nis}(F) \cong H/\im(\varphi).$$
If now $R$ is an essentially smooth henselian local ring, the induced action of $H(R)$ on $\underline{\pi}_0(F)(R)$ is transitive. Indeed, in the proof of the previous lemma we saw that every component of $F(R)$ has a representative of the form $(G_R,t_a) = a \cdot (G_R,\id)$. Therefore, as $H$ is $\A^1$-discrete and hence satisfies $H(R) \cong \underline{\pi}_0^{\A^1}(H)(R)$, $F$ is a pointed homogeneous $H$-space in the sense of Definition 4.6 of \cite{zbMATH06234203}. This allows us to apply Theorem 4.18 of \cite{zbMATH06234203} and we get that $\underline{\pi}_0^{\A^1}(F) \cong H/\im(\varphi)$ is $\A^1$-invariant.
\end{proof}
The $\A^1$-invariance of this quotient now yields the strong $\A^1$-invariance of the image and kernel sheaves.
\begin{thm}\label{im and coker}
Let $\varphi \colon G \to H$ be a morphism between strongly $\A^1$-invariant sheaves of groups. Then the sheaves $\im(\varphi)$ and $\ker(\varphi)$ are also strongly $\A^1$-invariant. If $H$ is abelian, then both $\im(\varphi)$ and  $\coker(\varphi)$ are strictly $\A^1$-invariant.
\end{thm}
\begin{proof}
We consider the fiber sequence
$$H/\im(\varphi) \to B\hspace{-1pt}\im(\varphi) \to B\hspace{-1pt}H$$
from the beginning of Section 2.4 of \cite{MR3748687}. By assumption, $B\hspace{-1pt}H$ is $\A^1$-local and $H/\im(\varphi)$ is $\A^1$-local by the previous Proposition. As $B\hspace{-1pt}H$ is connected, Lemma 2.2.10 of \cite{MR3654105} yields that also $B\hspace{-1pt}\im(\varphi)$ is $\A^1$-local, that is, $\im(\varphi)$ is strongly $\A^1$-invariant. By Lemma 2.7 of \cite{MR4998433} now also $\ker(\varphi)$ is strongly $\A^1$-invariant.

If $H$ is abelian, Proposition 2.8 of \cite{MR4998433} yields that every $\A^1$-invariant quotient of $H$ is strongly $\A^1$-invariant. Hence $\coker(\varphi)$ is strongly $\A^1$-invariant by Proposition \ref{prop}. The strict $\A^1$-invariance now follows from Theorem 5.46 of \cite{MR2934577}.
\end{proof}
So this is a proof of \cite[Theorem 1.5]{MR4442407} which circumvents the aforementioned issue with Lemma 2.9 of loc.\ cit. 
\begin{cor}\label{Hur}
The Hurewicz map $h \colon \underline{\pi}_1^{\A^1}(X) \to \underline{H}_1^{\A^1}(X)$ is an epimorphism for every pointed $\A^1$-connected Nisnevich sheaf $X$.
\end{cor}
\begin{proof}
Let $q \colon \underline{H}_1^{\A^1}(X) \twoheadrightarrow \coker(h)$ be the quotient map. By Theorem 6.1 and Corollary 6.23 \cite{MR2934577}, $\underline{\pi}_1^{\A^1}(X)$ is a strongly $\A^1$-invariant sheaf of groups and $\underline{H}_1^{\A^1}(X)$ is a strictly $\A^1$-invariant abelian sheaf. This allows us to apply the previous theorem and we obtain that $\coker(h)$ is strictly $\A^1$-invariant. Morel's weak Hurewicz theorem \cite[Theorem 6.35]{MR2934577} now gives us a bijection
\begin{center}
\begin{tikzcd}
\Hom(\underline{H}_1^{\A^1}(X), \coker(h)) \arrow[r, "- \circ h"] & \Hom(\underline{\pi}_1^{\A^1}(X), \coker(h)).
\end{tikzcd}
\end{center}
Since $q \circ h = 0 = 0 \circ h$, we obtain $q = 0$. As $q$ is an epimorphism, this yields $\coker(h) = 0$ and hence that $h$ is an epimorphism, as claimed.
\end{proof}
\bibliographystyle{alpha}
\bibliography{references}

\end{document}